\documentclass[11pt]{amsart}

\usepackage{amsmath, amssymb, amsthm}
\usepackage{geometry}
\usepackage{hyperref}

 \usepackage[utf8]{inputenc}
 \usepackage{geometry}
\usepackage{graphicx}
\usepackage{amsmath}
\usepackage{amssymb}
\usepackage{parskip}
\usepackage{amsthm}
\usepackage{listings}
\usepackage{tikz-cd}
\usepackage{bbm}
\usepackage{mathrsfs}
 \usepackage{listings}
 \usepackage{float}
 \usepackage{CJKutf8}
 \usepackage{hyperref}

\usepackage[backend=biber, style=numeric]{biblatex} % Load package and style
\hypersetup{
     colorlinks   = true,
     citecolor    = blue
}

  \hypersetup{linkcolor=blue}

\theoremstyle{plain}
\newtheorem*{prop}{Proposition}
\newtheorem*{theorem}{Theorem}
\newtheorem*{claim}{Claim}
\newtheorem*{lemma}{Lemma}

\newtheorem*{cor}{Corollary}
\newtheorem*{construction}{Construction}
\newtheorem*{rem}{Remark}
\theoremstyle{definition}

\newtheorem{defn}{Definition}
\newtheorem{ex}{Example}[section]

\newcommand{\PP}{\mathbb{P}}

\DeclareMathOperator{\rank}{rank}

\title[Local multilateral and pseudo  Nash equilibrium]{Local multilateral and pseudo  Nash equilibrium}

\author{Yasna Aminaei}
\address{Department of Mathematics, University of California, Berkeley}
\email{yasna.aminaei@berkeley.edu}

\author{Raymond Guo}
\address{Department of Mathematics, University of California, Berkeley}
\email{raym@berkeley.edu}

\date{\today}

\begin{document}

\begin{abstract}
    We work with n-player games in normal form. We say that a point is a $k$-lateral Totally Mixed Nash equilibrium (K-lateral TMNE) if no set of $k$ players can collude such that at least one player in the coalition strictly benefits \cite{multilateral}. In this paper we introduce a framework \ref{thorem3.1} to study different coalition-based totally mixed Nash equilibria by defining corresponding algebraic conditions that give rise to an algebraic variety. We then introduce coalition-based local Totally mixed Nash equilibria, and also define corresponding algebraic conditions giving rise to  different varieties that we study. In particular, we define k-pseudo TMNE to the set of points such that for each coalition, there is at least one player that cannot benefit from collusion, and proceed by giving examples and computational results for local k-pseudo TMNE in the $2\times2\times2$ case.  
\end{abstract}

\maketitle
\vspace*{-25pt}
\tableofcontents
\newpage
\section{Introduction}

Game theory studies strategic interactions among rational decision makers, and the notion of Nash equilibria is one of its central tools. Computing Nash equilibria can be formulated as a polynomial optimization problem, with its solutions described as the vanishing locus of a set of polynomials. This observation has led to interplay between game theory and algebraic geometry, where the theory of varieties and elimination techniques are used to investigate the structure of these equilibria.

In the classical study of standard Nash equilibria, every player acts separately and there are no coordinated plans made by groups of players. This has motivated several more strong notions of Nash equilibria: namely, k-strong Nash equilibria \cite{k-strong} which describes coalitions of of $k$ players selfishly trying to maximize their own payoff, and k-lateral Nash equilibria \cite{multilateral}, where a coalition of players change their mixed strategies so that each member of the coalition at least benefit. 

While the concept of a k-lateral totally mixed Nash equilibrium allows us to understand strategic stability better, it also introduces considerably more complicated optimization conditions. Consequently, the characterization of algebraic characterization becomes substantially more difficult, and little is known about the geometry of the corresponding sets of games.

The following theorem will allow us have a algebraic geometry viewpoint on studying k-lateral totally mixed Nash equilibrium \cite{multilateral} and k-pseudo Totally Mixed Nash equilibrium.
\begin{theorem}
    [\label{thorem3.1}Coalition payoff tensors and determinantal conditions]
    Let \(p\in\Delta^\circ\), let \(i\in[n]\), and let
\(\varnothing\neq J\subseteq[n]\).  The coalition \(J\) may or may not
contain the beneficiary \(i\).  Then the following are equivalent:
\begin{enumerate}
\item
\[
\pi_i(P)
=
\max_{X_J\in\prod_{j\in J}\Delta_{d_j-1}}
\pi_i(P_{J^c},X_J);
\]
\item
\[
G_{i,J,\alpha_J}(P_{J^c})
=
G_{i,J,\beta_J}(P_{J^c})
\quad
\text{for all }\alpha_J,\beta_J;
\]
\item
\[
\rank M_{i,J}(P)\leq1.
\]
\end{enumerate}
\end{theorem}

Even knowing this algebraic characterization, the computation is still very challenging. To overcome this computation challenge we introduce \nameref{local k-lateral} by replacing the condition that payoff functions are globally maximized with the condition that payoff functions are at critical points. We translate these conditions into algebraic conditions using Lagrange multiplier \ref{section lagrange}. This will give us explicit algebraic varieties whose points correspond to candidate equilibria. As soon as we have coallitions, we see that these varieties are independent of coallition size:

\begin{theorem}[\label{Local k lateral is not intresting}Local k-lateral TMNE is the same as L 2-lateral TMNE]
    In an $n$-player game, the Local $k$-lateral Totally Mixed Nash equilibria are the same for all $k \geq 2$.
\end{theorem}

This is one of our motivation to introduce the concept of k-pseudo Totally Mixed Nash Equilibrium. Informally, a totally mixed Nash equilibrium is k-pseudo if for each coallition, at least one player cannot benefit from collusion. This notion is weaker than the classical notion of Totally mixed Nash equilibria. Moreover, as shown later, k-strong equilibria occupy an intermediate position between k-lateral and k-pseudo equilibria, making them a natural object of study both theoretically and computationally. Algebraically, this concept is significantly more well-behaved, and thus is much easier to study with the tools of algebraic geometry. We then define \nameref{local k-pseudo} by again replacing global maximization conditions with critical point conditions.

In section \nameref{2*2*2 section} we give examples of local 2-pseudo TMNE in $2\times2\times2$ case and some computational results in this case.

As a supplement to this work, we have implemented Macaulay2 and Julia software for computing the codimensions of irreducible components and multidegree polynomials of Local $k$-lateral Totally Mixed Nash Equilibira for small numbers of players. The codes are available in \nameref{codes}.

\section{Preliminaries}

% \subsection{Definitions}

We work in the setting of finite normal form games. Using the notation fixed in \cite[Section 6.3]{sturmfels2002solving}, 
the game has $n$ players, labeled as $1,2,\cdots,n$. The $i$th player can select from the set of $d_i$ pure strategies denote by $[d_i] = \{1, 2,\cdots, d_i\}$. Each player $i$ has a \textbf{payoff tensor} denoted by $X^{(i)}$ which is a tensor of format $ d\mathrel{{:}{=}}d_1 \times d_2 \times \cdots \times d_n$ whose entries are arbitrary real numbers. The entry $X_{j_1,j_2,\cdots,j_n}^{(i)} \in \mathbb{R}$ of $X^{(i)}$ is the payoff for player $i$ if for each $k$, the $k$th player chooses pure strategy $j_k \in [d_k]$. We sometimes denote $j_1,j_2,\cdots,j_n$ by $\mathbf{j}$ and write $X_\mathbf{j}^{(i)}$ instead of $X_{j_1,j_2,\cdots,j_n}^{(i)}$

We view the $n$ players as random variables. The $i$th random variable has the state space $[d_i]$. For $j \in [d_i]$ we write $P_J^{(i)}$ for the probability that player $i$ choose the strategy $j$. The vector $P^{(i)}=(P_1^{(i)},P_2^{(i)},\cdots,P_{d_i}^{(i)}) \in \Delta_{d_i-1} \subseteq \mathbb{R}^{d_i}$
is called the \textbf{mixed strategy of player $i$}. Here $\Delta_{d_i-1}$ is the probability simplex, defined as the set of points where that $\sum_{j=1}^{d_i} P_J^{(i)}=1, \forall_{j \in [d_i]} P_J^{(i)} \geq 0$.

The players collectively choose a joint strategy, which is a joint probability distribution $P=(P^{(1)},\cdots,P^{(n)}) \in \Delta_d \mathrel{{:}{=}} \Delta_{d_1-1}\times \cdots\times\Delta_{d_n-1}$. 
The \textbf{expected payoff} $\pi_i(P)$ for player $i$ is the value of the multilinear form given by its payoff tensor, applied to these probability vectors. Directly computing, $\pi_i(P)=\sum_{\mathbf{j} \in [d_1]\times\cdots\times [d_n]} X_{\mathbf{j}}^{(i)} P_{j_1}^{(i)}\cdot P_{j_2}^{(i)}\cdot\cdots\cdot P_{j_n}^{(i)}$

\begin{defn}
    A point $P \in \Delta_d$ is called \textbf{Totally Mixed} if for $1 \leq i \leq n$, $P^{(i)}$ lies in the interior of the probability simplex. In other words, a point $P$ is totally mixed if every player has a nonzero chance of employing any of their pure strategies.
\end{defn}

\begin{defn}
    A point is called a \textbf{Nash Equilibrium} if $$\forall_{i}\pi_i(P)=\max_{x \in \Delta_{d_i-1}^\circ}\pi_i(P^{(1)},\cdots,x,P^{(i+1)},\cdot ,P^{(n)}).$$ In other words, a point is a Nash Equilibrium if no player can individually change their mixed strategy and, holding all other players' strategies fixed, improve their payoff. 
\end{defn}

The notion of a totally mixed Nash equilibrium (which is a point that is both totally mixed and a Nash equilibrium) is a central classical definition that we seek to generalize to coalitions, as follows:

\begin{defn}
    A point $P \in \Delta_d$ that is Totally Mixed is called a k-Pseudo Nash Equilibrium if for all sets of $k$ players $J=\{j_1,\cdots,j_k\}$ (also called $k$-coalitions) and all $i \in S$ we have $\pi_i(P)=\max_{X_J \in \Pi_{j \in J}\Delta_{d_j-1}^\circ} \pi_i(P_{J^c},X_J)$
\end{defn}

Restating the previous definition in words, a Totally Mixed Nash equilibrium is called k-Pseudo if for each coallition, there is at least one player that cannot benefit from collusion\newline 

To study this we will introduce an algebraic framework for studying different Totally Mixed Nash equilibria. We then define local coalition-based totally mixed Nash equilibria and view them through the lens of this new framework. This framework allows us to do explicit computations for a variety of "local" totally mixed Nash equilibria that contains the usual Nash equilibria in each case. 
\section{A Framework to Study Different coalition Based Totally Mixed Nash Equilibrium (TMNE)}

\subsection{Algebraic Conditions for Totally Mixed Nash Equilibria (TMNE)}
Let us start by a example in a 2-player case.

\begin{ex}
    Suppose Alice (write A) and Bob(write B) are playing a two-player game and Alice's mixed strategies is supported on every input, or in other words $p\in \Delta^{\circ}$. This is the same as saying A has totally mixed strategies. Also suppose A's pure strategies give different payoffs, or in other words, if B's strategies is fixed and A changes her strategy, she'll get different payoffs. Then: 
    \begin{claim}
        It is not a Nash Equilibrium
    \end{claim}
    \begin{proof}
        Suppose it is, then since A has nonzero support we can move the coefficients and the probability of each strategy to the ones with better payoff. So A will get a better payoff.
    \end{proof}
\end{ex}

In what follows we state a similar theorem for a n-player game where coalition $J$ can collude.

Let \(J\subseteq[n]\), and put
\[
d_J=\prod_{j\in J}d_j.
\]
For a joint pure strategy
\[
\alpha_J=(a_j)_{j\in J}
\in
\prod_{j\in J}[d_j],
\]
define the coalition payoff polynomial
\begin{equation}\label{eq:coalition-derivative}
G_{i,J,\alpha_J}(P_{J^c})
:=
\frac{\partial^{|J|}\pi_i}
{\prod_{j\in J}\partial x_{j,a_j}}.
\end{equation}
Multilinearity gives
\begin{equation}\label{eq:coalition-evaluation}
G_{i,J,\alpha_J}(P_{J^c})
=
\pi_i(P_{J^c},e_{\alpha_J}).
\end{equation}
This polynomial is independent of the variable blocks \(x_j\), \(j\in J\),
and has multidegree \(1\) in every block indexed by \(J^c\).

Order the \(d_J\) joint pure strategies of \(J\), and define
\begin{equation}\label{eq:coalition-matrix}
M_{i,J}(x)
=
\begin{pmatrix}
1&1&\cdots&1\\
G_{i,J,\alpha_J^{(1)}}
&
G_{i,J,\alpha_J^{(2)}}
&
\cdots
&
G_{i,J,\alpha_J^{(d_J)}}
\end{pmatrix}.
\end{equation}
The condition \(\rank M_{i,J}\leq1\) says that all joint pure strategies
of \(J\) give the same payoff to player \(i\), with \(P_{J^c}\) fixed.

\begin{theorem}
    [\label{thorem3.1}Coalition payoff tensors and determinantal conditions]
    Let \(p\in\Delta^\circ\), let \(i\in[n]\), and let
\(\varnothing\neq J\subseteq[n]\).  The coalition \(J\) may or may not
contain the beneficiary \(i\).  Then the following are equivalent:
\begin{enumerate}
\item
\[
\pi_i(P)
=
\max_{X_J\in\prod_{j\in J}\Delta_{d_j-1}}
\pi_i(P_{J^c},X_J);
\]
\item
\[
G_{i,J,\alpha_J}(P_{J^c})
=
G_{i,J,\beta_J}(P_{J^c})
\quad
\text{for all }\alpha_J,\beta_J;
\]
\item
\[
\rank M_{i,J}(P)\leq1.
\]
\end{enumerate}
\end{theorem}

\begin{proof}
    The equivalency of conditions 2,3 is obvious. 
    $2 \Rightarrow1:$ by \ref{eq:coalition-evaluation}, $\pi_i(P_{J^c},e_{\alpha_J}) =\pi_i(P_{J^c},e_{\beta_J}) \forall y_J\in\prod_{j\in J}\Delta_{d_j-1}$.
    
    $1\Rightarrow2:$ Suppose that is not the case and $\exists \alpha_J,\beta_J$ such that $G_{i,J,\alpha_J}(P_{J^c})\neq G_{i,J,\beta_J}(P_{J^c})$ which is the same as $$\pi_i(P_{J^c},e_{\alpha_J}) \neq \pi_i(P_{J^c},e_{\beta_J})$$ by multilinearity. So there is  $\alpha_J$ such that $\pi_i(P_{J^c},e_{\alpha_J})$ is maximum. Now by changing the mixed strategy so that the weight of $e_{\alpha_J}$ be more, player i get a better payoff which contradicts with 1. 
\end{proof}

\begin{construction}
    Define the variety $V_{i,J}$ to be $\{P:\rank M_{i,J}\leq 1\}$. Note that since $M_{i,J}$ is a matrix, $V_{i,J}$ is the vanishing of $2*2$ minors and therefore since each entry in this matrix is a polynomial in $n$ variables it is a variety.
\end{construction}

The above proposition gives us a framework to study different kinds of coalition based totally mixed Nash equilibrium.

For the rest of this paper, unless states otherwise, assume we are playing a finite normal game with n players. and coalition $S$ of $k$ players can change their mixed strategies.

\subsection{K-Lateral Totally Mixed Nash Equilibria}

\begin{defn}
    Assume $P$ is Totally Mixed. Then $P$ is $k$-strong iff $$\forall_J\not\exists_{X_J}\forall_{i \in S}\pi_i(P) <\pi_i(P_{J^c},X_J)$$
    \cite{k-strong}
\end{defn}

\begin{defn}
    Assume $P$ is Totally Mixed. Then $P$ is $k$-lateral iff for all S being a coalition of $k$ players, $$\forall_{X_J}\forall_{i \in J}\pi_i(P) \geq\pi_i(P_{J^c},X_J)$$
\end{defn}

Not that the condition for $k$-pseudo is a weaker condition than the condition for k-lateral Nash equilibrium and it is stronger than the condition for k-strong Nash equilibrium\cite{k-strong}. Meaning that the k-pseudo points contain all k-lateral points and are contained in the k-strong points of the space.

\begin{cor}
    Through the lens of prop \ref{thorem3.1}, this says that $$\forall_{J \textit{ being coalitions of k players}}, \rank M_{i,J}(P) \leq 1 \forall_{i \in J}$$ Which means that $P \in \cap_{J}\cap_{i \in J} V_{i,J}$ where the intersection is taken over all coalitions of k players.
\end{cor}

\subsection{K-Pseudo Totally Mixed Nash Equilibria}
Another way of understading definiiotn of k-Pseudo Totally Mixed Nash Equilibrum is as follows:  

Assume $P$ is Totally Mixed. Then $P$ is $k$-Pseudo iff $$\forall_J\forall_{X_J}\exists_{i \in J}\pi_i(P) \geq \pi_i(P_{J^c},X_J)$$
\begin{cor}
    Through the lens of prop \ref{thorem3.1}, this says that $\forall_{J, |J| = k}  \exists_{i \in J} \rank M_{i,J}(P) \leq 1$ Which means that $P \in \cap_{J}\cup_{i \in J} V_{i,J}$ where the intersection is taken over all coalitions of k players.
\end{cor}

\section{Local TMNE}\label{section lagrange}
\subsection{Lagrange Multipliers and Local Equilibria}

In Section 3, we gave an algebraic condition for when 

\[\pi_i(P) = \max_{X_J \in \prod_{j \in J} \Delta_{d_j - 1}} \pi_i(P_{J^c},X_J)\] 

This is to say that when $\pi_i$ is restricted so only the vectors corresponding to players in coallition $J$ can vary, it is globally maximized at $p$. Global maximums are critical points, and with this in mind, we also give an algebraic characterization of when $p$ is a critical point of $\pi_{J,i}(X_J) := \pi_i(P_{J^c},X_J)$, a function defined on $\prod_{j \in J} \Delta_{d_j - 1}$.

\begin{prop}\label{proposition 1}
    Define $\pi_{J,i}(X_J) := \pi_i(P_{J^c},X_J)$ as above, and define $\partial_{j,s}\pi_{J,i}$ for $j \in J$ and $1 \leq s \leq j$ to be the partial derivative of $\pi_{J,i}$ with respect to the $s$th entry in the vector corresponding to player $j$'s mixed strategy.

    The point $p$ (or more accurately, the entries of $p$ corresponding to the players in coallition $J$) is a critical point of $\pi_{J,i}(X_J) := \pi_i(P_{J^c},X_J)$ if and only if $\partial_{j,s} \pi_{i}(P) = \partial_{j,t} \pi_{i}(P)$ for all $s,t \leq d_j$.
    \begin{proof}
        We use Lagrange multipliers. We're looking to find a critical point of $\pi_{J,i}$ with respect to the conditions $\sum_{s=1}^{d_j} P_{j,s} = 1$ for each $j \in J$. The partial derivative $\partial_{j_0,s_0}$ of this condition is $1$ if $j_0 = j$, and 0 otherwise. Thus, letting $e_1,e_2,...,e_m$ be the players in $J$, lagrange multipliers yield that $p$ is a critical point if and only if the vector $(\nabla_{e_1}\pi_{J,i}(P_J),\nabla_{e_2}\pi_{J,i}(P_J),...,\nabla_{e_m}\pi_{J,i}(P_J))$ is a linear combination of the vectors $(0,...,0,\mathbbm{1},0,...,0)$ which have a $1$ as every entry corresponding to some fixed player $e_i$, and a 0 as every other entry.

        It is clear that this holds if and only if $\partial_{j,s} \pi_{J,i}(P_J) = \partial_{j,t} \pi_{J,i}(P_J)$ for all $s,t \leq d_j$, which is equivalent to the condition written above.
    \end{proof}
\end{prop}

We also seek to study varieties defined by the above conditions, as they are easier to compute. We define varieties corresponding to the definitions in section 3:

\begin{defn}[\label{local k-lateral}Local k-lateral totally mixed Nash equilibrium]
    \textbf{Local Totally Mixed k-lateral Nash Equilibria (L-k-lateral-TMNE)} are points $P \in \Delta^{\circ}$ (Totally Mixed) where for each collation $J$ of size $k$ and every $j \in J$, $P_J$ is a critical point of $\pi_{J,j}$ defined in the proposition above.
\end{defn}

\begin{defn}[\label{local k-pseudo}Local k-pseudo totally mixed Nash equilibrium]
    \textbf{Local Totally Mixed k-pseudo Nash Equilibria (L-k-Pseudo-TMNE)} are points $P \in \Delta^{\circ}$ (Totally Mixed) where for each collation $J$ of size $k$, there exists some $j \in J$ such that $P_J$ is a critical point of $\pi_{J,j}$ defined in the proposition above.
\end{defn}

We can immediately see

\begin{lemma}\label{lemma in 4.1}
    Totally Mixed $k$-lateral Nash Equilibria and $k$-pseudo Nash Equilibira are, respectively, local Totally Mixed $k$-lateral Nash Equilibria and $k$-pseudo Nash Equilibira.
    \begin{proof}
        The non-local versions require us to be at absolute maxima of the functions $\pi_{J,j}$. The local versions require critical points, and absolute maxima are critical points.
    \end{proof}
\end{lemma}

\subsection{Motivation for defining local k-pseudo Totally Mixed Nash Equilibrium}

In what follows, we prove in \ref{Local k lateral is not intresting} that for all $k \geq 2$ the L-k-lateral-TMNE is the same as L-2-lateral-TMNE. \newline This motivates us to define k-Pseudo-TMNE (and L-k-Pseudo-TMNE), so that the varieties do vary with coallition size.

% \begin{defn}
%     Assume $P$ is Totally Mixed. Then $P$ is $k$-strong iff $$\not\exists_{X_S}\forall_{i \in S}\pi_i(P) <\pi_i(P-S,X_S)$$
% \end{defn}

% \begin{defn}
%     Assume $P$ is Totally Mixed. Then $P$ is $k$-lateral iff $$\forall_{X_S}\forall_{i \in S}\pi_i(P) \geq\pi_i(P-S,X_S)$$
% \end{defn}

% Not that the condition for $k$-pseudo is a weaker condition than the condition for k-lateral Nash equilibrium and it is stronger than the condition for k-strong Nash equilibrium\cite{k-strong}. Meaning that the k-pseudo points contain all k-lateral points and are contained in the k-strong points of the space.

\begin{theorem}[\label{Local k lateral is not intresting}Local k-lateral TMNE is the same as L 2-lateral TMNE]
    In an $n$-player game, the Local $k$-lateral Totally Mixed Nash equilibria are the same for all $k \geq 2$.
\end{theorem}

    \begin{proof}
        
        By the proposition in 4.1, a $k$-lateral totally mixed Nash equilibrium is a point where $\partial_{j,s} \pi_{i}(p) = \partial_{j,t} \pi_{i}(P_J)$ for all coallitions $J$, all $i,j \in J$, and all $s,t \leq j$. If $|J| \geq 2$, then any pair of players will be in some coallition, so the set of conditions will be the same regardless of coallition size.

    \end{proof}

\section{Local 2-pseudo TMNE in $d=2\times2\times2$ case}\label{2*2*2 section}

\subsection{Examples}\label{examples}

Now we will give examples of such games. In the what follows assume we are working with a $2\times2\times2$ game
(meaning that $d=2\times2\times2$ so there are three players each with 2 choices)\newline

We use Lagrange multipliers to study the local 2-pseudo points of the space. Since the variety coming from the Lagrange multiplier matrix is easier to compute.

Define variety $M_{1,2}$ to be the $3\times 3$ minors of 
    $\begin{bmatrix} \nabla_{x_1} \pi_1 & \mathbbm{1}  & 0 \\ \nabla_{x_2} \pi_1  & 0 & \mathbbm{1} \end{bmatrix} = \begin{bmatrix} \partial_{x_1,1} \pi_1 & 1  & 0 \\ \partial_{x_1,2} \pi_1  & 1 & 0 \\ \partial_{x_2,1} \pi_1 & 0  & 1 \\ \partial_{x_2,2} \pi_1  & 0 & 1  \end{bmatrix}= \begin{bmatrix} \partial_{P_{1}^{(1)}} \pi_1 & 1  & 0 \\ \partial_{P_{2}^{(1)}} \pi_1  & 1 & 0 \\ \partial_{P_{1}^{(2)}} \pi_1 & 0  & 1 \\ \partial_{P_{2}^{(2)}}\pi_1  & 0 & 1  \end{bmatrix} $.\newline
    Similarly define $M_{1,3},M_{2,3},M_{2,1},M_{3,1},M_{3,2}$\newline 

    Now Define $V=(M_{1,2} \cup M_{2,1}) \cap (M_{1,3} \cup M_{3,1}) \cap (M_{3,2} \cup M_{2,3})$\newline 

By proposition in \ref{proposition 1} V is the variety of all the local 2-pseudo Nash equilibrium points.
    
    \begin{rem}
    By the lemma in \ref{lemma in 4.1}, V contains all the 2-pseudo Nash equilibrium points. 

    \end{rem}

    % \begin{proof}
    % {\color{red}As stated earlier, we will use lagrange multiplier. This is an optomization problem and we want to impose that $\forall_i \nabla_x \pi_i(P-S,X_S)$}
    % \end{proof}
    
      Recall $\pi_i=\Sigma_{j \in [2]\times [2] \times [2]} X_j^{(i)} P_{j_1}^{(1)}P_{j_2}^{(2)}P_{j_3}^{(3)}$. So the vanishing minor of $M_{1,2}$ matrix is when \begin{align*}
      \partial_{P_{1}^{(1)}} \pi_1 &=\partial_{P_{2}^{(1)}} \pi_1, \partial_{P_{1}^{(1)}} \pi_1\\
      &=\partial_{P_{2}^{(1)}} \pi_1 \Leftrightarrow \Sigma_{j \in \{{0}\}\times [2]\times [2]} (X_{1,j}^{(1)}-X_{2,j}^{(1)})P_{j_2}^{(2)}P_{j_3}^{(3)}\\
      &=\Sigma_{j \in [2] \times \{{0}\}\times [2]} (X_{j_1,1,j_3}^{(1)}-X_{j_1,1,j_3}^{(1)})P_{j_1}^{(1)}P_{j_3}^{(3)}\\
      &=0
      \end{align*}
      \label{one}
      (1)

In order to understand Local k-pseudo TMNE better. We will present some examples.

\begin{ex}
Consider a game where the payoff tensor of player 1,2 are constant. Then the whole space is a local 2-pseudo Totally Mixed Nash equilibrium.\newline This is because $M_{1,i}, M_{2,i}$ are always the whole space. So V is the whole space.
\end{ex}

    \begin{ex}
    Consider a game where player 3 has constant payoff tensor and player 1 has payoff tensor as follows: \newline 
    $a_1 \mathrel{{:}{=}}X_{1,1,1}^{(1)}-X_{2,1,1}^{(1)}, b_1 \mathrel{{:}{=}}X_{1,1,2}^{(1)}-X_{2,1,2}^{(1)}, c_1 \mathrel{{:}{=}}X_{1,2,1}^{(1)}-X_{2,2,1}^{(1)}, d_1 \mathrel{{:}{=}}X_{1,2,2}^{(1)}-X_{2,2,2}^{(1)}, a_1=b_1=c_1=d_1$. \newline 
    In this case, V is the whole space since the vanishing of $M_{1,2}, M_{3,1}, M_{3,2}$ is the whole space. 
    \end{ex}

    \begin{ex} 
    if player 3 has constant payoff tensor and $X_{i,j,1}^{(1)}=\alpha \in \mathbb{R}, X_{i,j,2}^{(1)}=\beta \in \mathbb{R}$ then V is the whole space.\newline 
    To see this note that since all the parentheses in \ref{one}(1) are zero, V is the whole space.
    \end{ex}

We will conclude this section by giving an example in which V is not the whole space. This can be achived by making sure that not all the parentheses in \ref{one}(1) are 0.

\begin{ex}
    Consider a game where player 3 has constant payoff tensor and player 1,2 payoff tensors are as follows:\newline
    $X_{1,2,1}^{(1)}=X_{2,2,1}^{(1)}, X_{1,1,2}^{(1)}=X_{2,1,2}^{(1)} (c_1=b_1=0)$ and $X_{2,1,1}^{(1)}=X_{2,2,1}^{(1)}, X_{1,1,2}^{(1)}=X_{1,2,2}^{(1)}$ 
    \newline (For easier notation set $(x,y)= (P_1^{(2)},P_1^{(3)})$.) \newline 
    Then $V=\{(x,x,y): y=\frac{x-1}{(\frac{a_1}{d_1}+1)x-1}\}$\newline 
    To see this, first consider the following lemma:
    \begin{lemma}
    because $X_{1,2,1}^{(1)}=X_{2,2,1}^{(1)}, X_{1,1,2}^{(1)}=X_{2,1,2}^{(1)} (c_1=b_1=0)$ if a point $(x,y)= (P_1^{(2)},P_1^{(3)})$ is in $M_{1,2}$  we have $y=\frac{x-1}{(\frac{a_1}{d_1}+1)x-1}$
\end{lemma}

\begin{proof}
    we know $P_2^{(2)}+P_1^{(2)}=1=P_2^{(3)}+P_1^{(3)}$ so rewriting the first condition and solving y for x. 
\end{proof}

now because $X_{2,1,1}^{(1)}=X_{2,2,1}^{(1)}, X_{1,1,2}^{(1)}=X_{1,2,2}^{(1)}$ similarly we have $P_1^{(3)}=\frac{P_1^{(1)}-1}{(A+1)P_1^{(1)}-1}$ in which $$A=\frac{X_{1,1,1}^{(1)}-X_{1,2,1}^{(1)}}{X_{2,1,2}^{(1)}-X_{2,2,2}^{(1)}}$$

\begin{lemma}
    $A=\frac{a_1}{d_1}$
\end{lemma}
\begin{proof}
We know $X_{2,1,1}^{(1)}=X_{2,2,1}^{(1)}=X_{1,2,1}^{(1)}$ so $a_1=X_{1,1,1}^{(1)}-X_{2,1,1}^{(1)}=X_{1,1,1}^{(1)}-X_{1,2,1}^{(1)}$ which is the numerator of A. And because $X_{2,1,2}^{(1)}=X_{1,1,2}^{(1)}=X_{1,2,2}^{(1)}$ we have that $$d_1=X_{1,2,2}^{(1)}-X_{2,2,2}^{(1)}=X_{2,1,2}^{(1)}-X_{2,2,2}^{(1)}$$ which is the denominator of A.
\end{proof}

From this lemma if we want a point in the vanishing of $M_{1,2}$ we should have $P_1^{(1)}=P_1^{(2)}$. Which shows that V is as stated.
\end{ex}

\subsection{Computational Results in the $2 \times 2 \times 2$ Case}

We discuss explicit computations in the setting where there are 3 players and each player has two pure strategies. In this case, as seen in \ref{examples}, the variety $X$ of local 2-pseudo Nash equilibria is 

\[X = (M_{1,2} \cup M_{2,1}) \cap (M_{1,3} \cup M_{3,1}) \cap (M_{3,2} \cup M_{2,3})\]

where $M_{i,j}$ is cut out by the determinants of the $3 \times 3$ minors of the matrix

\[\begin{bmatrix} \partial_{x_i,1} \pi_i & 1  & 0 \\ \partial_{x_i,2} \pi_i  & 1 & 0 \\ \partial_{x_j,1} \pi_i & 0  & 1 \\ \partial_{x_j,2} \pi_i  & 0 & 1  \end{bmatrix}\]

By distributing the intersections across the unions, we may instead view $X$ as the union of eight varieties ($M_{1,2} \cap M_{1,3} \cap M_{3,2}$, etc.). In the following section, we analyze basic properties of these eight varieties.

Straightforward computations show that the only determinants of this form are the polynomials $\partial_{x_k,1} \pi_i - \partial_{x_k,2} \pi_i$ where $k \in \{i,j\}$. Such polynomials are multihomogeneous in the three collections of 8 variables corresponding to each player's payoff tensor and the three collections of 2 variables corresponding to each player's mixed strategy, so we view $X$, and the eight varieties whose union yields $X$, as a subvariety of $\PP^7 \times \PP^7 \times \PP^7 \times \PP^1 \times \PP^1 \times \PP^1$.

We will now consider these eight subvarieties of $X$ in two cases. Recall that in $M_{i,j}$, we take partial derivatives of $\pi_i$, player $i$'s payoff function. When taking the eight intersections of the form
\[M_{i_0,j_0} \cap M_{i_1,j_1} \cap M_{i_2,j_2}\]
either $\{i_0,i_1,i_2\}$ is a set consisting of exactly two of the three players, or all three. These are natural cases to take because any pair of varieties in the same case are isomorphic: one can check directly by exhaustion that in any two intersections where the sets $\{i_0,i_1,i_2\}$ have the same size, we can change one intersection into another simply by relabeling the three players.

Using code shown in our appendix written in Julia and Macaulay2, we have found the following results regarding these two cases:

\subsubsection{Case 1: Exactly Two Players}

In six of our eight intersections, the set $\{i_0,i_1,i_2\}$ has exactly two players. In this setting, the variety has seven irreducible components: one has codimension 3, three have codimension 4, and three have codimension 5. In this case, we have also computed the multidegree polynomials of each variety, viewed as a subvariety of $\PP^7 \times \PP^7 \times \PP^7 \times \PP^1 \times \PP^1 \times \PP^1$. Letting $T_0,T_1,T_2$ be the variables corresponding to player $1,2,$ and $3$'s payoff tensors respectively and letting $T_3,T_4,T_5$ be the variables corresponding to player $1,2,$ and $3$'s mixed strategies, we have the following table of multidegrees

\begin{table}[H]
    \centering
    \begin{tabular}{c|c}
       Intersection & \text{Multidegree} \\
       \hline
        $M_{1,2} \cap M_{1,3} \cap M_{2,3}$ & $T_0T_3^2 + T_3^2T_4 + T_3^2T_5$\\
        \hline\\
        $M_{1,2} \cap M_{1,3} \cap M_{3,2}$ & $T_0T_3^2 + T_3^2T_4 + T_3^2T_5$\\
        \hline\\
        $M_{1,2} \cap M_{3,1} \cap M_{3,2}$ & $T_2T_5^2 + T_3T_5^2 + T_4T_5^2$\\
        \hline\\
        $M_{2,1} \cap M_{1,3} \cap M_{2,3}$ & $T_1T_4^2 + T_3T_4^2 + T_4^2T_5$\\
        \hline\\
        $M_{2,1} \cap M_{3,1} \cap M_{2,3}$ & $T_1T_4^2 + T_3T_4^2 + T_4^2T_5$\\
        \hline\\
        $M_{2,1} \cap M_{3,1} \cap M_{3,2}$ & $T_2T_5^2 + T_3T_5^2 + T_4T_5^2$
    \end{tabular}
\end{table}

The symmetry between the polynomials on the right hand side results, again, from the fact that these six varieties are isomorphic, and these isomorphisms are witnessed by relabeling indices.

\subsubsection{Case 2: All Three Players}

In two of our eight intersections, the set $\{i_0,i_1,i_2\}$ has all three players. In this setting, the variety has eight irreducible components: six have codimension 4, and two have codimension 5. Unfortunately in this case, the multidegree polynomial computation from the Macaulay2 code in the appendix was intractible, so we were not able to compute multidegrees.

\section{Appendix}\label{codes}

\subsection{Julia Code}

We give the Julia code used to yield some of the computational results in section 2.3. The code simply constructs the varieties by hand and uses the numerical\_irreducible\_decomposition function in HomotopyContinuation to compute the codimension and multidegrees.

\begin{verbatim}
using HomotopyContinuation
@var x0 x1 y0 y1 z0 z1

@var a000 a001 a010 a011 a100 a101 a110 a111
@var b000 b001 b010 b011 b100 b101 b110 b111
@var c000 c001 c010 c011 c100 c101 c110 c111

f11 =
    a000*y0*z0 + a001*y0*z1 +
    a010*y1*z0 + a011*y1*z1 -
    a100*y0*z0 - a101*y0*z1 -
    a110*y1*z0 - a111*y1*z1

f12 =
    a000*x0*z0 + a001*x0*z1 +
    a100*x1*z0 + a101*x1*z1 -
    a010*x0*z0 - a011*x0*z1 -
    a110*x1*z0 - a111*x1*z1

f13 =
    a000*x0*y0 + a010*x0*y1 +
    a100*x1*y0 + a110*x1*y1 - 
    a001*x0*y0 - a011*x0*y1 - 
    a101*x1*y0 - a111*x1*y1

f21 =
    b000*y0*z0 + b001*y0*z1 +
    b010*y1*z0 + b011*y1*z1 -
    b100*y0*z0 - b101*y0*z1 -
    b110*y1*z0 - b111*y1*z1

f22 =
    b000*x0*z0 + b001*x0*z1 +
    b100*x1*z0 + b101*x1*z1 -
    b010*x0*z0 - b011*x0*z1 -
    b110*x1*z0 - b111*x1*z1

f23 =
    b000*x0*y0 + b010*x0*y1 +
    b100*x1*y0 + b110*x1*y1 - 
    b001*x0*y0 - b011*x0*y1 - 
    b101*x1*y0 - b111*x1*y1

f31 =
    c000*y0*z0 + c001*y0*z1 +
    c010*y1*z0 + c011*y1*z1 -
    c100*y0*z0 - c101*y0*z1 -
    c110*y1*z0 - c111*y1*z1

f32 =
    c000*x0*z0 + c001*x0*z1 +
    c100*x1*z0 + c101*x1*z1 -
    c010*x0*z0 - c011*x0*z1 -
    c110*x1*z0 - c111*x1*z1

f33 =
    c000*x0*y0 + c010*x0*y1 +
    c100*x1*y0 + c110*x1*y1 - 
    c001*x0*y0 - c011*x0*y1 - 
    c101*x1*y0 - c111*x1*y1


F = [f11, f12, f13, f32, f33]


N = numerical_irreducible_decomposition(F)

\end{verbatim}

\subsection{Macaulay2 Code}

We give the Macaulay2 code used to yield the computational results in section 2.3.1. The code again constructs the varieties by hand and uses library functions in Macaulay2 to compute multidegree.

\begin{verbatim}
needsPackage "MultiprojectiveVarieties"


restart
KK = ZZ/101;
Ra = KK[a_(0,0,0)..a_(1,1,1)] -- variables of the first payoff tensor
Rb = KK[b_(0,0,0)..b_(1,1,1)] -- variables of the second payoff tensor
Rc = KK[c_(0,0,0)..c_(1,1,1)] -- variables of the third payoff tensor
Rx = KK[x_0..x_1]
Ry = KK[y_0..y_1]
Rz = KK[z_0..z_1]
R = Ra**Rb**Rc**Rx**Ry**Rz

exppayoff1 = sum(2, i-> sum(2, j-> sum(2, k-> a_(i,j,k)*x_i*y_j*z_k))) 
exppayoff2 = sum(2, i-> sum(2, j-> sum(2, k-> b_(i,j,k)*x_i*y_j*z_k))) 
exppayoff3 = sum(2, i-> sum(2, j-> sum(2, k-> c_(i,j,k)*x_i*y_j*z_k))) 

xx = matrix{{x_0,x_1}}
yy = matrix{{y_0,y_1}}
zz = matrix{{z_0,z_1}}

-- 1) equations defining totally mixed Nash equilibria
M1 = diff(xx,exppayoff1)||matrix{{1,1}}
M2 = diff(yy,exppayoff2)||matrix{{1,1}}
M3 = diff(zz,exppayoff3)||matrix{{1,1}}



I = ideal(det M1, det M2, det M3)
transpose gens I
contract(yy**zz, I_0)
contract(xx**zz, I_1)
contract(xx**yy, I_2)

-- I is defined by a global section of
-- E = O_P(0,1,1)+O_P(1,0,1)+O_P(1,1,0)
-- P = P^1xP^1xP^1

-- working in the Chow ring of P = ZZ[h_1,h_2,h_3]/<h_1^2,h_2^2,h_3^3>
-- I corresponds to (h_2+h_3)*(h_1+h_3)*(h_1+h_2) = 2*h_1*h_2*h_3

-- 2) equations defining "milder" k-strong Nash equilibria
M12 = diff(xx|yy,exppayoff1)||matrix{{1,1,0,0},{0,0,1,1}}
N12 = diff(xx|yy,exppayoff2)||matrix{{1,1,0,0},{0,0,1,1}}

M13 = diff(xx|zz,exppayoff1)||matrix{{1,1,0,0},{0,0,1,1}}
N13 = diff(xx|zz,exppayoff3)||matrix{{1,1,0,0},{0,0,1,1}}

M23 = diff(yy|zz,exppayoff2)||matrix{{1,1,0,0},{0,0,1,1}}
N23 = diff(yy|zz,exppayoff3)||matrix{{1,1,0,0},{0,0,1,1}}

I = (minors(3,M12))+(minors(3,M13))+(minors(3,M23));



-- decompose, minimalPrimes
g = flatten entries mingens I
g = take(g,5)
I = ideal(g)

-- print(codim I)
print(multidegree I)

\end{verbatim}
\newpage
\section{Acknowledgments and AI use statement} 

We are grateful to Bernd Sturmfels for connecting us and suggesting computational insight. We especially thankLuca Sodomaco for discussing ideas and for patiently answering many questions of ours. Large language models was used in coming up with \ref{thorem3.1}. While this theorem is interesting on its own, it holds no significance in the study of our main objectives which is Local k-lateral TMNE and Local k-pseudo TMNE. Additionally, we used LLMs to help us with writing the first draft of introduction. However, little of that first draft made it to our published work.
\printbibliography[]
%heading=bibintoc
\end{document}